\documentclass[12pt,reqno]{amsart}

\usepackage{amsfonts}
\usepackage{amsmath}
\usepackage{amssymb}
\usepackage{hyperref,thmtools}
\usepackage{amsthm}
\usepackage{verbatim}
\usepackage{ulem}
\usepackage{cancel}
\usepackage{tikz, tikz-cd}
\usepackage{ytableau}
\usepackage[nameinlink]{cleveref}
\hypersetup{colorlinks=true}

\theoremstyle{plain}
\newtheorem{theorem}{Theorem}[section]
\newtheorem{proposition}[theorem]{Proposition}

\theoremstyle{definition}

\theoremstyle{remark}
\newtheorem{remark}[theorem]{Remark}
\theoremstyle{example}

\numberwithin{equation}{section}

\usepackage[]{cite}

\newcommand{\ZZ}{\mathbb{Z}}

\newcommand\Par{\mathrm{Par}}

\newcommand\Des{\mathrm{Des}}

\newcommand\coarm{a'}

\newcommand\maj{\mathrm{maj}}

\newcommand\SSYT{\mathrm{SSYT}}
\newcommand\SYT{\mathrm{SYT}}

\newcommand{\QSym}{\mathrm{QSym}}

\newcommand\Set{\mathrm{Set}}

\newcommand{\wt}{\mathrm{wt}}

\newcommand{\Asc}{\mathrm{Asc}}
\newcommand{\Esp}{\mathrm{Esp}}
\newcommand{\Sp}{\mathrm{Sp}}
\newcommand{\ch}{\mathrm{ch}}
\newcommand{\coch}{\mathrm{coch}}

\title{Changing parameters in Hall--Littlewood functions: single column}
\author{Aritra Bhattacharya}
\address{School of Mathematics and Statistics, Beijing Institute of Technology, Beijing 102400, China} 
\email{matharitra@gmail.com}

\date{\today}
\begin{document}

\begin{abstract}
	Let $b_{\lambda,\mu}(q,t)$ be the transition matrix coefficients for the change of basis of Hall--Littlewood functions with parameter $t$ in terms of those with parameter $q$. In this article we prove a tableaux formula when $\mu$ is a single column. This involves proving tableaux formulas for the stable principal specialization with parameter $q$ for the Hall--Littlewood functions with parameter $t$. We recover a positivity result of Garsia, Haglund, Qiu and Romero.
\end{abstract}

\subjclass[2020]{05E05}

\keywords{Hall--Littlewood functions, Kostka--Foulkes polynomials, charge, symmetric functions}
	
	\maketitle

\section{Introduction}

In \cite{BDHT_HLtq} we discussed the problem of finding a `nice' combinatorial formula for the change of basis coefficients $b_{\lambda,\mu}(q,t)$ between the bases $(P_\lambda(t))_{\lambda \in \Par}$ and $(P_\lambda(q))_{\lambda \in \Par}$, where for a parameter $u$ and a partition $\lambda$, $P_\lambda(u)$ denotes the Hall--Littlewood $P$-functions. In equations:
\begin{align*}
	P_\lambda(t) = \sum_{\mu \in \Par}^{} b_{\lambda,\mu}(q,t) P_\mu(q).
\end{align*}
 There we found formulas for $b_{\lambda,\mu}(q,t)$ when $\lambda$ is a hook shape, as a sum over $\SSYT(\lambda,\mu)$, the set of semistandard Young tableaux of shape $\lambda$ and content $\mu$. Since at $t=0$, the Hall--Littlewood polynomials are the Schur functions, $b_{\lambda,\mu}(q,0)$ are the Kostka--Foulkes polynomials $K_{\lambda,\mu}(q)$. It is a classical result by Lascoux--Sch\"utzenberger \cite{LS_suruneFoulkes} that a combinatorial formula is given by a weighted enumeration of $\SSYT(\lambda,\mu)$ using a subtle statistic called charge, and denoted in this article by $\ch$. A detailed account of this result can be found in \cite{Butler_book}.  Thus \begin{align*}
 	b_{\lambda,\mu}(q,0) = K_{\lambda,\mu}(q) = \sum_{T \in \SSYT(\lambda,\mu)}^{} q^{\mathrm{ch}(T)}.
 \end{align*} On the other hand, the Hall--Littlewood polynomials are the monomial symmetric functions at $q=1$, and the monomial expansion formula for $P_\lambda(t)$ is also given as a sum over tableaux by Macdonald \cite{MacMainBook}, the weight of each tableau is denoted $\psi_T(t)$ in the notation of his book. Thus,
\begin{align*}
	b_{\lambda,\mu}(1,t) = \sum_{T \in \SSYT(\lambda,\mu)}^{} \psi_T(t).
\end{align*}
The formula for $b_{\lambda,\mu}(q,t)$ when $\lambda$ is of hook shape found in \cite{BDHT_HLtq} is also a sum over $\SSYT(\lambda,\mu)$, which term-by-term specializes to the above two limits at $t=0$ and $q=1$. There we also found such tableaux formulas for a few other `easy' shapes. In this article we find a formula with these properties for the case when $\mu$ is a single column. We describe the formula in the next paragraphs.

Let $\lambda \vdash n$.  When $\mu = (1^n)$, the partition of length $n$ with all parts equal to $1$, the semistandard Young tableaux of content $\mu$ are the standard (Young) tableaux. We denote the set of standard tableaux of shape $\lambda$ by $\SYT(\lambda)$. The statistic charge of a standard tableau $T$ in this case is given by 
\begin{align}\label{eq:chargeformula}
	\ch(T) = \sum_{i \in [n-1]\setminus \Des(T)}^{} (n-i),
\end{align} where $\Des(T)$ denotes the descent set of $T$, which is the set of $i$ which appears in a row strictly above the row in which $i+1$ appears.

Our result \Cref{th:blam1nmain} says that for $\lambda \vdash n$,
\begin{align*}
	b_{\lambda,(1^n)}(q,t) = \sum_{T \in \SYT(\lambda)}^{} q^{r(T)} \prod_{c \in \Esp(T)} (q^{n-T(c)+1}-t^{\wt(c)}) \prod_{c \in \Sp(T) \setminus \Esp(T)}^{} (1-t^{\wt(c)}).
\end{align*} We explain the rest of the notations in the main body of the paper. The sets $\Esp(T)$ and $\Sp(T)$ are due to a paper by Loehr, Serrano and Warrington \cite{LSW_transitionHL} where the expansion of Hall--Littlewood polynomials in the fundamental quasisymmetric basis is derived. 

In \cite{BDHT_HLtq} we showed that for $\lambda \vdash n$, $$ b_{\lambda,(1^n)}(q,t) = (q;q)_n \omega(P_\lambda(t))\bigg[\dfrac{1}{1-q}\bigg],$$ where $(q;q)_n = (1-q)(1-q^2)\ldots (1-q^n)$ and for a symmetric function $f$, the plethystic substitution $f\bigg[\dfrac{1}{1-q}\bigg] = f(1,q,q^2,\ldots)$, the stable principal specialization of $f$.

The monograph of Luoto, Mykytiuk and Willigenburg \cite{LMW_qSchurbook} explains how to naturally extend the $\omega$ involution on symmetric functions to the space of quasisymmetric functions. This tells us the $F$-expansion of $\omega(P_\lambda(t))$ from the $F$-expansion formula of Loehr--Serrano--Warrington. Using the principal specialization of fundamental quasisymmetric functions we get our formula.

In fact, our results can be proved in the generality of skew-shapes and our main result \Cref{th:blam1nmain} computes similar formulas for the stable principal specialization (with respect to variable $q$) of $P_{\lambda/\mu}(t)$ and $\omega(P_{\lambda/\mu}(t))$, in both cases we give two formulas, each of which is a sum over $\SYT(\lambda/\mu)$ and each term is a product.

\section{Proof}

\subsection{} Recall the definition of fundamental quasisymmetric functions $F_{n,D}$ for $D \subseteq [n-1]$, defined on $N$ variables by
\begin{align*}
	F_{n,D}(x_1,\ldots,x_N) = \sum_{\underline{i} \in I_{n,D}(N)}^{} x_{i_1}\ldots x_{i_n}
\end{align*} where $\underline{i} = (i_1,\ldots,i_n)$ and $$I_{n,D}(N) = \{\underline{i} = (i_1,\ldots,i_n) \in [N]^n \mid i_1 \leq \ldots \leq i_n \text{ and if } d \in D \text{ then } i_d < i_{d+1}   \}.$$

Define the reflection of $D \subseteq [n-1]$ by $D^r = \{n-d \mid d \in D\}$. 

\begin{proposition}\label{th:cD=cDr}
	Let $f$ be a homogeneous degree $n$ symmetric function. Write $$ f = \sum_{D \subseteq [n-1]}^{} c_D F_{n,D}.$$ Then $$c_D = c_{D^r} \text{ for all } D \subseteq [n-1].$$ 
\end{proposition}

\begin{proof}
	First, note that $I_{n,D}(N)$ is in bijection with $I_{n,D^r}(N)$ where $\underline{i} = (i_1,\ldots,i_n) \in I_{n,D}(N)$ corresponds to $\underline{j} = (j_1,\ldots,j_n) \in I_{n,D^r}(N)$, with $j_k = N+1-i_{n+1-k}$ for $1 \leq k \leq n.$ Thus
	\begin{align*}
		F_{n,D}(x_N,\ldots,x_1) &= \sum_{\underline{i} \in I_{n,D}(N)}^{} x_{N+1-i_1}\ldots x_{N+1-i_n} 
		\\
		&= \sum_{\underline{i} \in I_{n,D}(N)}^{} x_{N+1-i_{n}}\ldots x_{N+1-i_1} 
		\\
		&= \sum_{\underline{j} \in I_{n,D^r}(N)}^{} x_{j_1}\ldots x_{j_n} = F_{n,D^r}(x_1,\ldots,x_N).
	\end{align*}
	Since $f$ is symmetric, $f(x_1,\ldots,x_N) = f(x_N,\ldots,x_1)$. Therefore $c_D = c_{D^r}$ for all $D \subseteq [n-1]$.
\end{proof}

Luoto, Mykytiuk and Willigenburg \cite[(3.33)]{LMW_qSchurbook} defines $\omega: \QSym \to \QSym$ to be the automorphism defined by $\omega(F_{n,D}) = F_{n,([n-1]\setminus D)^r}$. \cite[\S 3.6]{LMW_qSchurbook} tells us that $\omega$ restricts to the classical $\omega$ involution of $\Lambda$.

\begin{remark}
	In \cite[(3.33)]{LMW_qSchurbook} $\omega$ is defined as $\omega(F_\alpha) = F_{\alpha^t}$ for a composition $\alpha$, where (\cite[\S 2.2]{LMW_qSchurbook}) $\Set(\alpha^t) = [n-1] \setminus \Set(\alpha_k,\ldots,\alpha_1)$. Here $\Set(\alpha) = \{\alpha_1,\alpha_1+\alpha_2,\ldots,\alpha_1+\ldots+\alpha_{k-1}\}$ for a composition $\alpha = (\alpha_1,\ldots,\alpha_k)$ of length $k$ and sum $n$. Since
	\begin{align*}
		\Set(\alpha_k,\ldots,\alpha_1) &= \{\alpha_k, \alpha_k+\alpha_{k-1},\ldots, \alpha_k+\ldots+\alpha_2\} 
		\\
		&= \{n-(\alpha_1+\ldots+\alpha_{k-1}),\ldots, n-\alpha_1\} = \Set(\alpha)^r,
	\end{align*} thus, $[n-1] \setminus \Set(\alpha_k,\ldots,\alpha_1) = [n-1] \setminus \Set(\alpha)^r$. Hence the $\omega$ above agrees with the $\omega$ in the book of Luoto, Mykytiuk and Willigenburg.
\end{remark}

\begin{proposition}\label{th:fprincsums}
	Let $f$ be a homogeneous degree $n$ symmetric function with fundamental quasisymmetric expansion
	\begin{align*}
		f = \sum_{D \subseteq [n-1]}^{} c_DF_{n,D},
	\end{align*} and for $j \in [n-1]$, let
	$$ v_1(j) = n-j \qquad \hbox{ and } \qquad v_2(j) = j.$$
	Then, for $i \in \{1,2\}$,
	\begin{align}\label{eq:Pprincsum}
		(q;q)_n \, f\bigg[\dfrac{1}{1-q}\bigg] = \sum_{D \subseteq [n-1]}^{} c_D \, q^{\sum_{j \in D}^{} v_i(j)}
	\end{align}
	and
	\begin{align}\label{eq:omegaPprincsum}
		(q;q)_n \, \omega(f)\bigg[\dfrac{1}{1-q}\bigg] = \sum_{D \subseteq [n-1]}^{} c_D \, q^{\sum_{j \in D^c}^{} v_i(j)}
	\end{align} where for  $D \subseteq [n-1]$, we let $D^c = [n-1] \setminus D$.	
\end{proposition}

\begin{proof}
	Since \cite[Lemma 7.19.10]{EC2}, 
	\begin{equation}
		F_{n,D}(1,q,q^2,\ldots) = \dfrac{1}{(q;q)_n}\cdot q^{\sum_{i \in D}^{} (n-i)} = \dfrac{1}{(q;q)_n}\cdot q^{\sum_{i \in D^r}^{} i}
	\end{equation} 
	we can write
	\begin{align*}
		(q;q)_n \, f\bigg[\dfrac{1}{1-q}\bigg] &= \sum_{D \subseteq [n-1]}^{} c_D \, q^{\sum_{i \in D}^{} (n-i)} 
	\end{align*}
	and the right hand side is
	\begin{align*}
		\sum_{D \subseteq [n-1]}^{} c_D \, q^{\sum_{i \in D^r}^{} i}
		= \sum_{D \subseteq [n-1]}^{} c_{D^r} \, q^{\sum_{i \in D}^{} i}
		= \sum_{D \subseteq [n-1]}^{} c_{D} \, q^{\sum_{i \in D}^{} i}
	\end{align*}
	since $c_D = c_{D^r}$ by \Cref{th:cD=cDr}. This proves \eqref{eq:Pprincsum}.
	
	Using the definition of $\omega$ on $F$ and \Cref{th:cD=cDr} again we get,
	\begin{align*}
		\omega(f) = \sum_{D \subseteq [n-1]}^{} c_D \, F_{n,(D^c)^r} = \sum_{D \subseteq [n-1]}^{} c_{(D^c)^r} \, F_{n,D} = \sum_{D \subseteq [n-1]}^{} c_{D^c} \, F_{n,D}.
	\end{align*}
	Thus,
	\begin{align*}\label{eq:Plamprinc=sumcDqpowerDcomp}
		(q;q)_n \, \omega(f)\bigg[\dfrac{1}{1-q}\bigg] = \sum_{D \subseteq [n-1]}^{} c_{D^c} \, q^{\sum_{i \in D}^{} (n-i)} 
		= \sum_{D \subseteq [n-1]}^{} c_{D} \, q^{\sum_{i \notin D}^{} (n-i)}
	\end{align*}
	and the right hand side is 
	\begin{align*}
		\sum_{D \subseteq [n-1]}^{} c_{D} \, q^{\sum_{i \in (D^c)^r}^{}i}
		= \sum_{D \subseteq [n-1]}^{} c_{D} \, q^{\sum_{i \in (D^r)^c}^{}i}
		= \sum_{D \subseteq [n-1]}^{} c_{D^r} \, q^{\sum_{i \in D^c}^{}i}
		= \sum_{D \subseteq [n-1]}^{} c_{D} \, q^{\sum_{i \in D^c}^{}i}.
	\end{align*}
	This proves \eqref{eq:omegaPprincsum}.
\end{proof}

\subsection{}

\cite[Theorem 19]{LSW_transitionHL} gives the $F$-expansion of $P_{\lambda/\mu}(t)$, which we describe below. We make use of notations from Macdonald's book \cite{MacMainBook} for coleg $\ell'(c) = i-1$ and coarm $a'_\lambda(c) = j-1$ of a cell $c = (i,j) \in \lambda$. 

For a standard Young tableau $T$ of shape $\lambda/\mu$, the \textit{special cells} $\mathrm{Sp}(T)$ are the cells of $\lambda/\mu$ outside the first column.
A \textit{starred standard tableau} of shape $\lambda/\mu$ is a pair $(T,E)$ where $T \in \SYT(\lambda/\mu)$ and $E \subseteq \mathrm{Sp}(T)$. In other words, we take a standard tableau of shape $\lambda/\mu$ and star certain boxes which are not in the first column. The set of starred standard tableaux of shape $\lambda/\mu$ is denoted by $\SYT^*(\lambda/\mu)$. The \textit{weight} of a special cell $(i,j)$ is \begin{align}
	\wt(i,j) &= \# \{ (u,j-1)\in \lambda/\mu\mid u \geq i \hbox{ and } T(u,j-1)<T(i,j) \} 
	\nonumber
	\\
	&\qquad + \# \{(u,j-1) \in \mu \mid u \geq i \}.
\end{align}
Let \begin{align}
	\wt(E) = \sum_{c \in E}^{} \wt(c).
\end{align} 

For a standard tableau $T$ with $n$ boxes (with possibly skew shape), let $T^{-1}(k)$ be the cell with filling $k$. The \textit{descent set} $\Des(T)$ of $T$ is the set of $1 \leq k \leq n-1$ such that $k+1$ appears in a lower row of $T$ than $k$.

The \textit{ascent set} of $(T,E)$, denoted $\Asc(T,E)$ is 
\begin{align}
	\Asc(T,E)
	={}& \Des(T)\cup
	\left\{
	k\in[n-1]\ \middle|\ 
	\begin{aligned}
		&\coarm_\lambda(T^{-1}(k+1))
		=\coarm_\lambda(T^{-1}(k))+1,\\
		&\qquad\text{and }T^{-1}(k+1)\in E
	\end{aligned}
	\right\}.
\end{align}

\begin{theorem}{\normalfont\cite[Theorem 19]{LSW_transitionHL}}\label{th:LSWPtoF}
	Let $|\lambda/\mu|=n$. With the above notations,
	\begin{align}\label{eq:LSWPtoF}
		P_{\lambda/\mu}(t) = \sum_{(T,E) \in \SYT^*(\lambda/\mu)}^{} (-1)^{\# E} t^{\wt(E)} F_{n,\Asc(T,E)}.
	\end{align}
\end{theorem}

\subsection{} We are now ready to state and prove our main result. 
As in \cite[\S 5.3]{LSW_transitionHL}, define for $T \in \SYT(\lambda/\mu)$,
\begin{align*}
	\Esp(T) = \{ c \in \Sp(T)\mid \Asc(T,\{c\}) \neq \Asc(T,\emptyset) \}.
\end{align*}
In other words,
\begin{align}
	\Esp(T) = \{T^{-1}(j+1)\mid \coarm_\lambda(T^{-1}(j))+1 = \coarm_\lambda(T^{-1}(j+1)) \text{ and } j \notin \Des(T) \}.
\end{align}
Define
\begin{align}
	r(T) = \sum_{\substack{j \in [n-1] \setminus \Des(T) \\ T^{-1}(j+1) \notin \Esp(T) }}^{} (n-j) \qquad \hbox{ and } \qquad 	r'(T) = \sum_{\substack{j \in [n-1] \setminus \Des(T) \\ T^{-1}(j+1) \notin \Esp(T) }}^{} j.
\end{align}

The \textit{cocharge} and \textit{major index} of a standard tableau $T$ are respectively
\begin{align*}
	\coch(T) = \sum_{j \in \Des(T)}^{} (n-j) \qquad \hbox{ and } \qquad \maj(T) = \sum_{j \in \Des(T)}^{} j.	
\end{align*}

\begin{theorem}\label{th:blam1nmain}
	Let $\mu \subset \lambda$ be partitions with $|\lambda/\mu| = n$. Then 
	\begin{align}
		&(q;q)_n \omega(P_{\lambda/\mu}(t))\bigg[\dfrac{1}{1-q}\bigg]
		\nonumber
		\\
		&= \sum_{T \in \SYT(\lambda/\mu)}^{} q^{r(T)} \prod_{c \in \Esp(T)} (q^{n-T(c)+1}-t^{\wt(c)}) \prod_{c \in \Sp(T) \setminus \Esp(T)}^{} (1-t^{\wt(c)})
		\label{eq:omegarTprod}
		\\
		&= \sum_{T \in \SYT(\lambda/\mu)}^{} q^{r'(T)} \prod_{c \in \Esp(T)} (q^{T(c)-1}-t^{\wt(c)}) \prod_{c \in \Sp(T) \setminus \Esp(T)}^{} (1-t^{\wt(c)}), 
		\label{eq:omegarprimeTprod}
	\end{align}
	and
	\begin{align}
		&(q;q)_nP_{\lambda/\mu}(t)\bigg[\dfrac{1}{1-q}\bigg]
		\nonumber	
		\\
		&=
		\sum_{T\in\SYT(\lambda/\mu)}
		q^{\mathrm{coch}(T)}
		\prod_{c\in\Esp(T)}
		\left(1-q^{n-T(c)+1}t^{\wt(c)}\right)
		\prod_{c\in\Sp(T)\setminus\Esp(T)}
		\left(1-t^{\wt(c)}\right)
		\label{eq:cochmainth}
		\\
		&=\sum_{T\in\SYT(\lambda/\mu)}
		q^{\maj(T)}
		\prod_{c\in\Esp(T)}
		\left(1-q^{T(c)-1}t^{\wt(c)}\right)
		\prod_{c\in\Sp(T)\setminus\Esp(T)}
		\left(1-t^{\wt(c)}\right).
		\label{eq:majmainth}
	\end{align}
\end{theorem}

\begin{proof}
	
	Define
	\begin{align*}
		v_1(j) = n-j \qquad \hbox{ and } \qquad v_2(j) = j.
	\end{align*}
	
	\noindent By \Cref{th:fprincsums}, for $k \in \{1,2\}$,
	\begin{align}\label{eq:Pprincsigned}
		(q;q)_nP_{\lambda/\mu}(t)\!\left[\frac1{1-q}\right]
		=
		\sum_{(T,E)\in \SYT^*(\lambda/\mu)}(-1)^{\# E}t^{\wt(E)}
		q^{\sum_{j \in \Asc(T,E)}^{} v_k(j)}, 
	\end{align}
	and
	\begin{align}\label{eq:omegaPprincsigned}
		(q;q)_n\omega (P_{\lambda/\mu}(t))\!\left[\frac{1}{1-q}\right] = \sum_{(T,E)\in \SYT^*(\lambda/\mu)}(-1)^{\# E}t^{\wt(E)}
		q^{\sum_{j \in [n-1] \setminus \Asc(T,E)}^{} v_k(j)}.
	\end{align}
	
	We will show that when we fix a $T \in \SYT(\lambda/\mu)$ and run the sum over all $E \subseteq \Sp(T)$ in the right hand sides of \eqref{eq:Pprincsigned} and \eqref{eq:omegaPprincsigned}, we get the summands in the statement of the theorem. In other words, after fixing a $T$, the sum should turn out to be a product over the boxes of $\Sp(T)$, and each box contributes a factor.
	
	For clarity, we first explain how the right hand side of \eqref{eq:omegaPprincsigned} when $k=1$ can be written as the right hand side of \eqref{eq:omegarTprod}. i.e., we will show that 
	\begin{align}
		\sum_{E \subseteq \Sp(T)}^{} (-1)^{\# E} t^{\wt(E)} q^{\sum_{i \in [n-1] \setminus \Asc(T,E)}^{} (n-i)}
		\label{eq:lhscompn-i}
	\end{align} is equal to 
	\begin{align}
		q^{r(T)} \prod_{c \in \Esp(T)} (q^{n-T(c)+1}-t^{\wt(c)}) \prod_{c \in \Sp(T) \setminus \Esp(T)}^{} (1-t^{\wt(c)}).
		\label{eq:rhscompn-i}
	\end{align}
	
	This is obtained by analyzing the contribution of each box of $\Sp(T)$. We can write each summand of \eqref{eq:lhscompn-i} as a product over boxes of $c \in \Sp(T)$, with each box contributing a weight 
	\begin{align}
		(-1)^{\chi_{c \in E}} t^{\wt(c) \chi_{c\in E}} q^{(n-T(c)+1)\chi_{T(c)-1 \notin \Asc(T,E)}},
		\label{eq:boxbyboxinproof}
	\end{align} where $\chi$ is the standard indicator function, with value $1$ or $0$, depending on true or false.
	Here note that if $c \in E$ then by definition it controls whether $T(c)-1$ is in $\Asc(T,E)$ or not, and consequently in the terms we see the shift by $1$ in the exponent of $q$.
	
	We will show that when $c \in \Esp(T)$, the contribution is either $q^{n-T(c)+1}$ or $-t^{\wt(c)}$, and when $c \in \Sp(T) \setminus \Esp(T)$ the contribution is either $1$ or $-t^{\wt(c)}$ with an additional factor of $q^{n-T(c)+1}$ if  $T(c)-1 \notin \Des(T)$, and these factors sum up to $r(T)$.
	
	Suppose $T(c) = j+1$. 
	
	If $c \in \Esp(T)$, then $j$ is in the column immediately left of the column containing $j+1$ and $j \notin \Des(T)$. If $c \notin E$ then $T(c)-1 \notin \Asc(T,E)$ and the contribution from $c$ is $q^{n-T(c)+1}$. If $c \in E$, then $T(c)-1 \in \Asc(T,E)$, so the contribution from $c$ is $(-t^{\wt(c)})$.
	
	If $c \in \Sp(T) \setminus \Esp(T)$, then either $\coarm(T^{-1}(j))+1 \neq \coarm(T^{-1}(j+1))$, or $j \in \Des(T)$. In this case $j \in \Des(T)$ if and only if $j \in \Asc(T,E)$. If $j \in \Des(T)$, the unstarred and starred choices contribute $1$ and $-t^{\wt(c)}$ respectively. If $j \notin \Des(T)$, they contribute $q^{n-j}$ and $-q^{n-j}t^{\wt(c)}$ respectively. Thus the contribution from all the cells in $\Sp(T) \setminus \Esp(T)$ is $q^{r(T)} \prod_{c \in \Sp(T) \setminus \Esp(T)}^{} (1-t^{\wt(c)})$. This gives \eqref{eq:omegarTprod}.
	
	
	Next, note that if we took in \eqref{eq:lhscompn-i} the power of $q$ to be $\sum_{i \in [n-1]\setminus \Asc(T,E)}^{} v_k(i)$ instead then the only change in the box by box weight from \eqref{eq:boxbyboxinproof} will be the exponent of $q$ changed to $v_k(T(c)-1)\chi_{T(c)-1 \notin \Asc(T,E)}$, and the rest of the proof works with those corresponding changes in the $q$-exponent, giving \eqref{eq:omegarprimeTprod}.
	
	
	If instead, we changed the exponent of $q$ in \eqref{eq:lhscompn-i} to be $\sum_{i \in \Asc(T,E)}^{} v_k(i)$ then note that if $c \in \Sp(T) \setminus \Esp(T)$ then as above the observation $j \in \Des(T)$ if and only if $j \in \Asc(T,E)$ gives the extra powers of $q$ as $\coch(T)$ for $k=1$ and $\maj(T)$ for $k=2$. This proves \eqref{eq:cochmainth} and \eqref{eq:majmainth}, respectively.	
\end{proof}

\subsection{}

In \cite[(5.3)]{BDHT_HLtq}, we showed that for $\lambda \vdash n$, \begin{align}\label{eq:blam1n=omegaPprinc}
	b_{\lambda,(1^n)}(q,t) = (q;q)_n \omega(P_\lambda(t))\bigg[\dfrac{1}{1-q}\bigg].
\end{align}

In fact, we can generalize the definition to consider $b_{\lambda/\mu,\nu}(q,t)$ defined by 
\begin{align*}
	P_{\lambda/\mu}(t) = \sum_{\nu}^{} b_{\lambda/\mu,\nu}(q,t)P_\nu(q).
\end{align*}

\begin{proposition}\label{th:bskew1n=princ}
	Suppose $\lambda/\mu$ is a skew shape with $n$ boxes. Then
	\begin{align}\label{eq:bskew1n=princ}
		b_{\lambda/\mu,(1^n)}(q,t) = (q;q)_n \omega (P_{\lambda/\mu}(t))\bigg[\dfrac{1}{1-q}\bigg].
	\end{align}
\end{proposition}

\begin{proof}
	Write $P_{\lambda/\mu}(t)$ in the $P(t)$ basis  as 
	\begin{align*}
		P_{\lambda/\mu}(t) = \sum_{\nu}^{} d_{\lambda/\mu,\nu}(t) P_\nu(t).
	\end{align*}
	Then composing with transition to $P(q)$ gives
	\begin{align*}
		P_{\lambda/\mu}(t) = \sum_{\gamma}^{} \bigg(\sum_{\nu}^{} d_{\lambda/\mu,\nu}(t)b_{\nu,\gamma}(q,t)\bigg) P_\gamma(q).
	\end{align*}
	Thus,
	\begin{align*}
		b_{\lambda/\mu,(1^n)}(q,t) &= \sum_{\nu}^{} d_{\lambda/\mu,\nu}(t)b_{\nu,(1^n)}(q,t)
		\\
		&= \sum_{\nu}^{} d_{\lambda/\mu,\nu}(t) (q;q)_n \, \omega (P_{\nu}(t))\bigg[\dfrac{1}{1-q}\bigg]
		\\
		&= (q;q)_n \, \omega\bigg(\sum_{\nu}^{} d_{\lambda/\mu,\nu}(t) P_{\nu}(t)\bigg)\bigg[\dfrac{1}{1-q}\bigg]
		\\
		&= (q;q)_n \omega(P_{\lambda/\mu}(t))\bigg[\dfrac{1}{1-q}\bigg].
	\end{align*}
	
\end{proof}

Our formula \eqref{eq:omegarTprod} thus gives a formula for $b_{\lambda/\mu,(1^{|\lambda/\mu|})}(q,t)$ as a sum over standard Young tableaux of shape $\lambda/\mu$. The contribution from each tableau at $t=0$ gives $q^{\ch(T)}$, since for standard tableaux $$ \ch(T) = \sum_{j \in [n-1] \setminus \Des(T)}^{} (n-j).$$ When $q=1$, the contribution from each tableau is $\psi_T(t)$ of Macdonald's book. Thus \eqref{eq:omegarTprod} gives a formula for $b_{\lambda/\mu,(1^{|\lambda/\mu|})}(q,t)$ which term by term restricts to the charge formula and Macdonald's monomial expansion formula.

\subsection{}
Since for $T \in \SYT(\lambda)$, $|\Sp(T)| = |\lambda|-\ell(\lambda)$, \Cref{th:blam1nmain} implies the following positivity property.
\begin{proposition}
	For a partition $\lambda$ and $k \in \ZZ_{\geq 0}$,
	\begin{align*}
		\dfrac{(q;q)_{|\lambda|}}{(1-q)^{|\lambda|-\ell(\lambda)}}P_\lambda(q^k)\bigg[\dfrac{1}{1-q}\bigg] \in \ZZ_{\geq 0}[q].
	\end{align*}
\end{proposition}

Specializing \Cref{th:blam1nmain} at $t=1$ we get formulas for principal specialization of monomial and forgotten symmetric functions. Here the sums run over the set of all standard tableaux $T$ with $\Esp(T) = \Sp(T)$. Let $$\mathcal G_\lambda:=\{T\in\SYT(\lambda):\Esp(T)=\Sp(T)\}.$$ 
A standard tableau $T$ is in $\mathcal{G}_\lambda$ if and only if for every $k \geq 2$, if $k$ is outside the first column then $k-1$ lies in the column just left of the column containing $k$ and in a weakly lower row. For such a $T$, 
\begin{align*}
	\Des(T) = \{k-1 \mid 2 \leq k \leq n \text{ and } k \text{ appears in the first column} \}.
\end{align*}
For such $T$, $r(T) = 0$ and $r'(T) = 0$.
So 
\begin{align*}
	(q;q)_{|\lambda|} m_\lambda\bigg[\dfrac{1}{1-q}\bigg] = \sum_{T \in \mathcal{G}_\lambda}^{} q^{\mathrm{coch}(T)} \prod_{c \in \Sp(T)}^{} (1-q^{n-T(c)+1}) = \sum_{T \in \mathcal{G}_\lambda}^{} q^{\maj(T)} \prod_{c \in \Sp(T)}^{} (1-q^{T(c)-1}),
\end{align*} 
and
\begin{align*}
	(q;q)_{|\lambda|}f_\lambda\bigg[\dfrac{1}{1-q}\bigg] = \sum_{T \in \mathcal{G}_\lambda}^{} \prod_{c \in \Esp(T)}^{} (q^{n-T(c)+1}-1) = \sum_{T \in \mathcal{G}_\lambda}^{} \prod_{c \in \Esp(T)}^{} (q^{T(c)-1}-1),
\end{align*} where $f_\lambda = \omega(m_\lambda)$ is the forgotten symmetric function. In particular, 
\begin{align*}
	\dfrac{(q;q)_{|\lambda|}}{(q-1)^{|\lambda|-\ell(\lambda)}}f_\lambda\bigg[\dfrac{1}{1-q}\bigg] \in \ZZ_{\geq 0}[q],
\end{align*} which is \cite[Proposition 1.1]{Garsiaetal-epositivityresultsandconjectures} of Garsia, Haglund, Qiu, Romero.

\section{Acknowledgements}

We thank Ole Warnaar for helpful comments on a draft of this paper.

\section{AI use statement}

The result \autoref{th:blam1nmain} statement and proof are both obtained with assistance from KIMI K3.1. The author verified the argument, wrote the manuscript and used KIMI for light edits.

\bibliographystyle{alpha}
\bibliography{main}

\end{document}